\documentclass[11pt]{amsart}
\usepackage[letterpaper,margin=1in]{geometry}
\usepackage{amsmath,amssymb,mathtools}
\usepackage{hyperref}
\hypersetup{hidelinks,hypertexnames=false,pdftitle={Relative asymptotic optimality of finite Hermite Gabor windows},pdfauthor={Josiah Park}}
\numberwithin{equation}{section}
\newtheorem{theorem}{Theorem}[section]
\newtheorem{proposition}[theorem]{Proposition}
\newtheorem{lemma}[theorem]{Lemma}

\theoremstyle{definition}

\theoremstyle{remark}

\newtheorem*{theorem*}{Theorem}
\newtheorem*{proposition*}{Proposition}
\newtheorem*{lemma*}{Lemma}
\newtheorem*{corollary*}{Corollary}
\newtheorem*{remark*}{Remark}
\makeatletter
\newcommand{\namedlabel}[2]{\def\@currentlabel{\textnormal{(#2)}}\label{#1}}
\makeatother

\newcommand{\R}{\mathbb R}
\newcommand{\C}{\mathbb C}

\newcommand{\Z}{\mathbb Z}
\newcommand{\cF}{\mathcal F}
\newcommand{\cJ}{\mathcal J}
\newcommand{\cE}{\mathcal E}
\newcommand{\abs}[1]{\lvert#1\rvert}
\newcommand{\norm}[1]{\lVert#1\rVert}
\DeclareMathOperator{\Arg}{Arg}

\title[Relative optimality of finite Hermite windows]{Relative asymptotic optimality of finite Hermite Gabor windows}
\author{Josiah Park}
\date{December 4, 2026}

\begin{document}
\begin{abstract}
We study the difference energy of windows generating orthonormal
critical Gabor bases of $\C^{N}$, $N=d^{2}$, and the window proposed by
Lammers and Stampe: the canonical Zak normalization of the positive
ground vector of the finite harmonic oscillator. We prove that this window is relatively asymptotically optimal along
odd $d$. With the
full squared-edge normalization $A_d$, its energy is
$2\pi\log d+O(1)$, while the minimum $a_d$ over the whole admissible
class satisfies $a_d\ge2\pi\log d-7\pi\log\log d-O(1)$; hence
$A_d(f_d)/a_d\to1$. The lower bound holds for every admissible Zak
array with logarithmic energy, with no assumption on the number,
location, or sign of its phase defects: a bilinear interpolation of the
covariant phase transfers the discrete energy to growing circular
annuli, and the twisted boundary condition of the Zak torus forces total
integer charge one. The upper bound rests on a fourth-order
approximation of the finite ground vector by a periodized Gaussian,
which transfers the energy of the Gaussian Zak phase to the
finite-Hermite candidate. The result does not assert exact or local optimality in a fixed
dimension.
\end{abstract}
\maketitle

\section{Main theorem}
\label{sec:intro}

For $d\ge1$ put $N=d^{2}$, equip $\C^{N}$ with its Euclidean inner
product, and take all indices modulo $N$. Define the cyclic shift, the
difference, and the unitary Fourier transform by
\begin{equation}\label{eq:operators}
 (T_Nf)(j)=f(j+1),\qquad D_N=I-T_N,\qquad
 (\cF_Nf)(k)=N^{-1/2}\sum_{j=0}^{N-1}e^{2\pi ijk/N}f(j),
\end{equation}
and put
\begin{equation}\label{eq:energy}
 G_N=D_N^{*}D_N+\cF_N^{*}D_N^{*}D_N\cF_N,\qquad
 E_N(f)=\langle f,G_Nf\rangle,\qquad
 A_d(f)=d^{2}E_{d^{2}}(f).
\end{equation}
Thus $E_N(f)=\norm{D_Nf}^{2}+\norm{D_N\cF_Nf}^{2}$ measures the joint
roughness of a vector and of its Fourier transform. With
$(M_Nf)(j)=e^{2\pi ij/N}f(j)$, a vector $f$ is \emph{admissible} if
\begin{equation}\label{eq:admissible}
 \{T_N^{nd}M_N^{md}f:0\le n,m<d\}
\end{equation}
is an orthonormal basis of $\C^{N}$, that is, if $f$ generates an
orthonormal critical Gabor basis. Write
\[
 a_d=\min\{A_d(f):f\text{ admissible}\}.
\]
There is no additional Fourier-eigenvector condition in this class.
Multiplying the energy by $d^{2}$ does not alter the minimizers at a
fixed dimension; it is the mesh rescaling under which the finite
Balian--Low phenomenon has logarithmic size, and it is essential when
the asymptotics are stated.

The Balian--Low theorem \cite{Balian,Low,Grochenig} asserts that a
generator of an orthonormal Gabor basis of $L^{2}(\R)$ at critical
density cannot be well localized in both time and frequency. Lammers and
Stampe \cite{LammersStampe} formulated a finite-dimensional analogue in
terms of \eqref{eq:energy}, and Nitzan and Olsen \cite{NitzanOlsen}
proved that the minimum rescaled energy grows like $\log d$.
In the normalization \eqref{eq:energy}, their theorem gives
$c\log d\le a_d\le C\log d$ for large $d$ with unspecified constants
$c,C$. The present paper identifies the leading constant and compares it
with the energy of a specific candidate.

The candidate is built from the finite harmonic oscillator. In standard
coordinates,
\begin{equation}\label{eq:oscillator}
 (G_Nf)(j)=\bigl(4-2\cos(2\pi j/N)\bigr)f(j)-f(j-1)-f(j+1),
\end{equation}
so a sufficiently large multiple of the identity minus $G_N$ is a
nonnegative irreducible matrix. By the Perron--Frobenius theorem, $G_N$
has a simple lowest eigenvalue with a strictly positive Euclidean unit
eigenvector $g_{0,d}$, unique up to phase. Let
\begin{equation}\label{eq:candidate}
 Z_N=\cF_d\otimes I_d,\qquad
 \cJ(v)(j)=\frac{v(j)}{d\,\abs{v(j)}},\qquad
 f_d=Z_N^{*}\cJ(Z_Ng_{0,d}),
\end{equation}
whenever all entries of $Z_Ng_{0,d}$ are nonzero. Here $Z_N$ is the
finite Zak transform; Section~\ref{sec:zak} records its coordinates. The
conjecture of Lammers and Stampe \cite[Conjecture~V.2]{LammersStampe}
asserts that for odd $d$ the entries of $Z_Ng_{0,d}$ are nonzero and
that $f_d$ minimizes $E_N$ among admissible windows. The theorem below concerns relative asymptotic optimality; it does not
assert that the candidate is an exact or a local minimizer in a fixed
dimension.

\begin{theorem}[Relative asymptotic optimality]\label{thm:main}
For every sufficiently large odd $d$, the vector $f_d$ is well defined
and admissible. As $d\to\infty$ through odd integers,
\begin{equation}\label{eq:candidate-energy}
 A_d(f_d)=2\pi\log d+O(1),
\end{equation}
and there is a constant $C$ independent of $d$ such that
\begin{equation}\label{eq:two-sided}
 2\pi\log d-7\pi\log\log d-C\le a_d\le2\pi\log d+C.
\end{equation}
Consequently
\begin{equation}\label{eq:quotient}
 \frac{E_{d^{2}}(f_d)}{\min_fE_{d^{2}}(f)}=\frac{A_d(f_d)}{a_d}
 \longrightarrow1 .
\end{equation}
More precisely, $0\le A_d(f_d)-a_d\le7\pi\log\log d+O(1)$, and the
relative error is $O(\log\log d/\log d)$.
\end{theorem}

The lower bound in \eqref{eq:two-sided} is a statement about every
admissible window, not only about minimizers, and it does not depend on
the parity of $d$.

The constant $2\pi$ is the energy of one unit phase winding in the full
Dirichlet normalization. The universal obstruction comes from the
twisted boundary condition of the Zak torus, which forces the total
integer defect of every admissible phase array to equal one, regardless
of how defects of opposite signs are distributed or merged. The role of
the Hermite construction is to realize this coefficient with a
controlled core and a smooth exterior phase.

Several limitations should be stated at the outset. The coefficient
seven in \eqref{eq:two-sided} is a byproduct of the cutoffs in the
lower-bound argument, not a claimed optimal constant. No explicit
starting dimension is supplied. Relative optimality does not imply
exact or local optimality: a fixed positive improvement in $A_d$ is
compatible with a quotient tending to one because the optimal energy
itself diverges logarithmically. The argument does not show that the
optimality gap $A_d(f_d)-a_d$ converges or remains bounded; it proves only the
displayed $O(\log\log d)$ upper bound on the gap. Nor does it establish
uniqueness of asymptotically optimal windows.

The lower-bound mechanism is a version of the growing-ball method for
phase vortices, familiar from the discrete XY model and from
Ginzburg--Landau theory
\cite{Sandier,Jerrard,AlicandroDeLucaGarroniPonsiglione,CicaleseOrlandoRuf}.
These references provide the vortex-method context; their results are
not invoked as theorems about the twisted discrete torus considered here. The discrete magnetic
interpolation, the seam bookkeeping, and the degree argument needed for
the Zak problem are carried out explicitly in
Section~\ref{sec:lower}. On the upper-bound side, the two analytic
inputs---spectral convergence of the finite oscillator with a
fourth-order correction, and the location and simplicity of the zero of
the Gaussian Zak transform---are proved in Appendix~\ref{sec:analytic};
they are not assumed as hypotheses.

\subsection*{Conventions}
All logarithms are natural, and $h=d^{-1}$ throughout. Constants $C$,
$c$ are positive, independent of $d$, and may change from line to line;
a subscript records a dependence. The theorem concerns the unitary
interpretation of the finite Fourier and Zak transforms. Reversing the
sign in the exponent of \eqref{eq:operators} consistently only permutes
Zak coordinates and does not change the candidate, admissibility, or the
energy. All comparisons with other conventions are made after converting to
the unitary Fourier normalization in \eqref{eq:operators}.

\subsection*{Organization}
Section~\ref{sec:zak} expresses admissibility and energy in Zak coordinates.
Section~\ref{sec:upper} proves the candidate estimate, Section~\ref{sec:lower}
proves the universal lower bound, and Section~\ref{sec:completion} completes
the main theorem. Appendix~\ref{sec:analytic} supplies the analytic inputs.
The result numbers and tags (U1)--(U14), (L1)--(L19), and (A1)--(A10)
follow the paper indexed by the companion formalization. Additional helper
statements are named but unnumbered.

\section{The Zak formulation}
\label{sec:zak}

Write $j=qd+r$ with $0\le q,r<d$. The finite Zak transform
\eqref{eq:candidate} acts by
\begin{equation}\label{eq:zak}
 (Z_Nf)(q,r)=d^{-1/2}\sum_{b=0}^{d-1}e^{2\pi iqb/d}f(bd+r).
\end{equation}
It is unitary on $\C^{N}$, and the standard criterion for critical
orthonormality is $\abs{(Z_Nf)(q,r)}=1/d$ for all $q,r$. Thus every
admissible vector is represented uniquely by an arbitrary unit-modulus
array $\zeta=dZ_Nf$ on the $d\times d$ fundamental square, and
conversely. Extend $\zeta$ to $\Z^{2}$ by
\begin{equation}\label{eq:gluing}
 \zeta(q+d,r)=\zeta(q,r),\qquad
 \zeta(q,r+d)=e^{-2\pi iq/d}\zeta(q,r).
\end{equation}
These are gluing rules for the extension, not restrictions on the
$d^{2}$ free phases.

\begin{lemma*}[Energy in Zak coordinates]\namedlabel{lem:zak-energy}{Energy in Zak coordinates}
For every admissible $f$ with Zak array $\zeta=dZ_Nf$, extended by
\eqref{eq:gluing},
\begin{equation}\label{eq:zak-energy}
 A_d(\zeta):=d^{2}E_{d^{2}}\bigl(Z_N^{*}(\zeta/d)\bigr)
 =\sum_{q,r=0}^{d-1}\Bigl(\abs{\zeta(q,r+1)-\zeta(q,r)}^{2}
 +\abs{e^{2\pi ir/d^{2}}\zeta(q+1,r)-\zeta(q,r)}^{2}\Bigr).
\end{equation}
Every positive-direction edge of the discrete torus occurs exactly once,
including both seams, and there is no factor $1/2$. The minimum $a_d$ is
attained.
\end{lemma*}

\begin{proof}
The identities $T_N\cF_N=\cF_NM_N$ and unitarity give
$\norm{D_N\cF_Nf}=\norm{(I-M_N)f}$. Directly from \eqref{eq:zak},
\[
 (Z_NT_Nf)(q,r)=(Z_Nf)(q,r+1),\qquad
 (Z_NM_Nf)(q,r)=e^{2\pi ir/d^2}(Z_Nf)(q+1,r),
\]
where the first expression uses the twisted extension at $r=d-1$.
Parseval's identity and $Z_Nf=\zeta/d$ now give
\eqref{eq:zak-energy}, including both seams. The admissible class
is the torus of unit-modulus arrays, which is compact, and $A_d$ is
continuous on it.
\end{proof}

\section{Candidate energy}
\label{sec:upper}

\subsection{Exact discrete gauge and the Gaussian trial}
Let $F=Z\phi$. The Schwartz sum \eqref{eq:continuous-zak} is smooth,
and its exact gluing laws are
\begin{equation}\tag{U1}\label{U1}
 F(x+1,y)=e^{2\pi iy}F(x,y),\qquad F(x,y+1)=F(x,y).
\end{equation}

In this section $d$ is odd and large, $h=d^{-1}$, $x_m=mh$, $y_n=nh$,
and $F=Z\phi$ as in Appendix~\ref{sec:zak-zero}. By Proposition~\ref{prop:zero}, with $a=\partial_xF(z_0)\ne0$,
\begin{equation}\tag{U2}\label{U2}
 F(z_0+(s,t))=a(s+it)+O(s^2+t^2).
\end{equation}
In particular, the odd grid misses the zero $z_0$. Define
the Gaussian phase samples
\begin{equation}\label{eq:U}
 U_{m,n}=\frac{F(x_m,y_n)}{\abs{F(x_m,y_n)}},\qquad0\le m,n<d,
\end{equation}
extended off the grid square by $U_{m+d,n}=e^{2\pi in/d}U_{m,n}$ and
$U_{m,n+d}=U_{m,n}$. This extension is consistent at corners and follows
from \eqref{U1}. The array $W$ of \eqref{eq:W} has exactly the
same gluing, because the discrete Zak transform satisfies the identities
\eqref{U1} on lattice translates. Thus $U$, $W$, and $W-U$ are
twisted arrays in the same Hilbert space, and $\cE_h$ of
\eqref{U3} applies to each.

It is convenient to have the energy also in the coordinates in which the
discrete Zak transform of a vector in $\C^{d^{2}}$ is usually written.
For $b\in\C^{d^{2}}$ put
\begin{equation}\label{eq:discrete-zak}
 Z_db(m,n)=\sum_{r=0}^{d-1}b(m-dr)e^{2\pi inr/d},\qquad0\le m,n<d.
\end{equation}

\begin{lemma*}[Reindexed energy]\namedlabel{lem:reindex}{Reindexed energy}
Let $v$ be a $d\times d$ array extended by
\begin{equation}\label{eq:gluing-mn}
 v_{m+d,n}=e^{2\pi in/d}v_{m,n},\qquad v_{m,n+d}=v_{m,n},
\end{equation}
and define
\begin{equation}\tag{U3}\label{U3}
 \cE_h(v)=\sum_{m,n=0}^{d-1}\Bigl(\abs{v_{m+1,n}-v_{m,n}}^{2}
 +\abs{v_{m,n+1}-e^{2\pi im/d^{2}}v_{m,n}}^{2}\Bigr),
\end{equation}
where values at $m=d$ and $n=d$ use \eqref{eq:gluing-mn}. If
$\zeta$ satisfies \eqref{eq:gluing} and $v_{m,n}=\zeta(-n\bmod d,\,m)$,
then $v$ satisfies \eqref{eq:gluing-mn} and $A_d(\zeta)=\cE_h(v)$.
Moreover, with $h_d=\sqrt d\,g_{0,d}$,
\begin{equation}\label{eq:zak-identity}
 Z_dh_d(m,n)=d\,(Z_Ng_{0,d})(-n\bmod d,\,m),
\end{equation}
so that, whenever $f_d$ is defined,
\begin{equation}\label{eq:W}
 W_{m,n}=\frac{Z_dh_d(m,n)}{\abs{Z_dh_d(m,n)}}
 =d\,\cJ(Z_Ng_{0,d})(-n\bmod d,\,m)
 \qquad\text{and}\qquad A_d(f_d)=\cE_h(W).
\end{equation}
\end{lemma*}

\begin{proof}
An increasing $r$-edge is an increasing $m$-edge, which gives the first
term of \eqref{U3}. A $q$-edge from $q$ to $q+1$, reindexed by
$n=-q-1$, becomes an edge from $n+1$ to $n$; its magnetic multiplier is
$e^{2\pi ir/d^{2}}=e^{2\pi im/d^{2}}$, and
$\abs{e^{i\varphi}v_{m,n}-v_{m,n+1}}=\abs{v_{m,n+1}-e^{i\varphi}v_{m,n}}$.
The gluing \eqref{eq:gluing} translates into \eqref{eq:gluing-mn}.
Identity \eqref{eq:zak-identity} follows from \eqref{eq:zak} and
\eqref{eq:discrete-zak} by the substitution $b=-r$, and \eqref{eq:W}
follows by dividing by the modulus.
\end{proof}

Formula \eqref{U3} is the discrete covariant Dirichlet energy
in the fixed gauge $\mathsf A=2\pi x\,dy$, without a factor $1/2$. The
proof of Theorem~\ref{thm:main} first obtains a sharp trial energy for
$W$ and then a matching leading lower bound valid for every array with
logarithmic energy.

\subsection{A lattice vortex estimate with its normalization}
\label{sec:vortex}

\begin{proposition}[Vortex energy of the Gaussian phase]\label{prop:vortex}
As $d\to\infty$ through odd integers,
\begin{equation}\tag{U4}\label{U4}
 \cE_h(U)=2\pi\log(1/h)+O(1).
\end{equation}
\end{proposition}

\begin{proof}
All implied constants are independent of odd $d$. Fix $0<R<1/8$. In the
disk $B_{2R}(z_0)$ write $z=s+it$, $r=\abs z$, and $V(z)=z/\abs z$. By
\eqref{A10} and the corresponding first-derivative Taylor
estimate,
\begin{equation}\tag{U5}\label{U5}
 M(z)=\frac{F(z_0+z)}{A_0z}=1+O(r),\qquad
 \abs{\nabla M(z)}\le C\quad(0<r<2R).
\end{equation}
Indeed, writing $F(z_0+z)=A_0z+G(z)$ one has $G=O(r^{2})$ and
$\nabla G=O(r)$, and differentiating $G/(A_0z)$ proves \eqref{U5}.
Shrink $R$ so that $\abs M\ge1/2$, let $B=M/\abs M$, and let
$e^{i\alpha}=A_0/\abs{A_0}$. Then
\begin{equation}\tag{U6}\label{U6}
 e^{-i\alpha}\frac{F(z_0+z)}{\abs{F(z_0+z)}}=V(z)B(z)=V(z)+R_{*}(z),
 \qquad\abs{R_{*}(z)}\le Cr,\quad\abs{\nabla R_{*}(z)}\le C,
\end{equation}
where the last bound uses $\abs{\nabla V}\le1/r$. No smooth extension of
$R_{*}$ through the origin is asserted or needed.

\emph{Reduction to the unmagnetized $V$-energy.} Let
$r_{m,n}=\abs{(x_m,y_n)-z_0}$. For a grid basepoint with
$4h\le r_{m,n}<R$, each forward edge segment stays at distance at least
$3r_{m,n}/4$ from $z_0$ and lies in $B_{2R}$ for small $h$. Hence
\eqref{U6} gives an $O(h)$ difference between the ordinary $U$-edge
increment, after removing the harmless constant $e^{i\alpha}$, and the
corresponding $V$-edge increment. The magnetic multiplier in the
$y$-edge alters the former by at most
$\abs{e^{2\pi im/d^{2}}-1}\le2\pi h$. Since
$\abs{V(z+he_j)-V(z)}\le Ch/r_{m,n}$, the difference of the two squared
edge lengths is bounded by
\begin{equation}\tag{U7}\label{U7}
 C\Bigl(\frac{h^{2}}{r_{m,n}}+h^{2}\Bigr).
\end{equation}
Summed over these basepoints and both directions, \eqref{U7}
is $O(1)$. Partition the disk into dyadic shells $r\asymp\rho_k=2^{k}h$:
a shell has at most $C(\rho_k/h)^{2}$ grid sites, so its contribution
from $h^{2}/r$ is at most $C\rho_k$, and $\sum_{\rho_k\le R}\rho_k=O(R)$;
the $h^{2}$ terms sum to $O(1)$.

There are only $O(1)$ sites with $r_{m,n}<4h$, and each squared edge of
unit phases is at most $4$, so these core edges cost $O(1)$ whether or
not an edge approaches the zero closely. On basepoints outside
$B_R(z_0)$, the phase $F/\abs F$ has a uniformly bounded derivative along
all forward edge segments for small $h$; the only seams are identified
by the smooth, exact gluing \eqref{U1}. Each ordinary increment
is $O(h)$, the $y$-magnetic correction is also $O(h)$, and there are
$O(h^{-2})$ such sites, so their squared edges total $O(1)$. We have
reduced \eqref{U4}, up to $O(1)$, to the unmagnetized $V$-edge
energy over the sites with $4h\le r_{m,n}<R$.

\emph{The singular Riemann sum.} For those sites, Taylor's theorem along
an edge, with $\abs{\nabla V}\le C/r$ and $\abs{\nabla^{2}V}\le C/r^{2}$,
gives
\begin{equation}\tag{U8}\label{U8}
 \Bigl|\abs{V(z+he_j)-V(z)}^{2}-h^{2}\abs{\partial_jV(z)}^{2}\Bigr|
 \le C\frac{h^{3}}{r^{3}}.
\end{equation}
The shell count makes the sum of \eqref{U8} $O(1)$: on a shell
of radius $\rho_k$ its bound is $Ch/\rho_k=C2^{-k}$. Also
\begin{equation}\tag{U9}\label{U9}
 \abs{\partial_sV}^{2}+\abs{\partial_tV}^{2}=1/r^{2}.
\end{equation} Consequently the
vortex edge energy is
\[
 \sum_{4h\le r_{m,n}<R}\frac{h^{2}}{r_{m,n}^{2}}+O(1).
\]
Associate to each included grid point the square $Q_{m,n}$ of side $h$
centered there. As $r_{m,n}\ge4h$, the mean-value bound
$\abs{\nabla(r^{-2})}\le Cr^{-3}$ on its square gives
\[
 \Bigl|\int_{Q_{m,n}}\frac{dw}{\abs{w-z_0}^{2}}-\frac{h^{2}}{r_{m,n}^{2}}\Bigr|
 \le C\frac{h^{3}}{r_{m,n}^{3}},
\]
and the sum of these errors is $O(1)$ by the same shells. The union of
the squares differs from the annulus $4h\le r<R$ only in strips of width
$O(h)$ around its two circles; the integral of $r^{-2}$ over the inner
strip is $O(1)$ and over the outer strip is $O(h/R)$. Thus
\begin{equation}\tag{U10}\label{U10}
 \sum_{4h\le r_{m,n}<R}\frac{h^{2}}{r_{m,n}^{2}}
 =\int_{4h<r<R}\frac{ds\,dt}{r^{2}}+O(1)
 =2\pi\log\frac R{4h}+O(1)=2\pi\log(1/h)+O(1).
\end{equation}
This is a direct justification rather than an appeal to a
smooth-function Riemann-sum theorem. Combining the reduction with
\eqref{U10} proves \eqref{U4}. The angular integral is
$\int_0^{2\pi}d\theta=2\pi$; the coefficient would be $\pi$ only for an
energy carrying an extra factor $1/2$, which \eqref{U3} does
not contain.
\end{proof}

\subsection{Quantitative transfer to the finite-Hermite phase}
\label{sec:transfer}
The uniform approximation from the appendix, in the present coordinates, is
\begin{equation}\tag{U11}\label{U11}
 Z_dh_d(m,n)=c_d\{F(x_m,y_n)+h^2Z\psi(x_m,y_n)\}+O(h^3).
\end{equation}

\begin{proposition*}[Transfer]\namedlabel{prop:transfer}{Transfer}
For all sufficiently large odd $d$,
\begin{equation}\tag{U12}\label{U12}
 \abs{W_{m,n}-U_{m,n}}\le\frac{Ch^{2}}{r_{m,n}},
\end{equation}
\begin{equation}\tag{U13}\label{U13}
 \norm{W-U}_{\ell^{2}(\{0,\dots,d-1\}^{2})}=O\bigl(h\sqrt{\log(1/h)}\bigr).
\end{equation}
\end{proposition*}

\begin{proof}
Dividing \eqref{A9} by the positive constant $c_d$ leaves
the phase of $Z_dh_d$ unchanged and gives
$\sup_{m,n}\abs{c_d^{-1}Z_dh_d(m,n)-F(x_m,y_n)}\le Ch^{2}$ for small
$h$. Corollary~\ref{cor:nonvanishing} ensures that $W$ exists. The
elementary normalization inequality
$\bigl|p/\abs p-q/\abs q\bigr|\le2\abs{p-q}/\abs q$ and
$\abs{F(x_m,y_n)}\ge cr_{m,n}$ give \eqref{U12}.

The half-offset odd grid has $r_{m,n}\ge h/\sqrt2$. Dyadic counting as in
the proof of Proposition~\ref{prop:vortex}, up to a disk containing the
unit square, gives
\[
 \sum_{m,n}\frac{h^{2}}{r_{m,n}^{2}}=O(\log(1/h)),
\]
and squaring \eqref{U12} gives the bound in
\eqref{U13}. Put $\delta=W-U$, a twisted array in the same
space, and let $\mathsf D_h$ be the pair of covariant forward
differences in \eqref{U3}, so that
$\cE_h(v)=\norm{\mathsf D_hv}_{2}^{2}$. Its two weighted shifts are
unitary, including the twisted boundary shift, so
$\norm{\mathsf D_h\delta}_{2}\le2\sqrt2\norm\delta_{2}$. By
\eqref{U4}, $\norm{\mathsf D_hU}_{2}=O(\sqrt{\log(1/h)})$.
Polarization and Cauchy--Schwarz give
\begin{equation}\tag{U14}\label{U14}
 \abs{\cE_h(W)-\cE_h(U)}
 \le2\norm{\mathsf D_hU}_{2}\norm{\mathsf D_h\delta}_{2}
 +\norm{\mathsf D_h\delta}_{2}^{2}
 =O\bigl(h\log(1/h)\bigr)=o(1).
\end{equation}
This is the required energy bound.
\end{proof}

\begin{corollary*}[Candidate energy]\namedlabel{cor:candidate}{Candidate energy}
As $d\to\infty$ through odd integers,
$A_d(f_d)=\cE_h(W)=2\pi\log d+O(1)$.
\end{corollary*}

\begin{proof}
Combine \eqref{eq:W}, Proposition~\ref{prop:vortex}, and
Proposition~\ref{prop:transfer}.
\end{proof}

\begin{remark*}The uniform $O(h^{2})$ approximation of the unnormalized Zak transform
is more than sufficient to transfer the total energy by $O(1)$, and
even by $o(1)$. The phase error itself is not uniformly $O(h^{2})$:
\eqref{U12} correctly allows $O(h)$ at the sites
nearest the zero, and it is the summed norm that makes the transfer
work. The proof uses the exact twisted seam in both arrays rather than
treating a nonperiodic phase as periodic.
\end{remark*}

\section{Universal lower bound}
\label{sec:lower}

This section proves Theorem~\ref{thm:lower}. Let $d\ge3$, let
$\zeta$ be a unit-modulus array satisfying the gluing \eqref{eq:gluing},
and recall from Lemma~\ref{lem:zak-energy} that \eqref{eq:gluing}
specifies the lift of $\zeta$ to $\Z^{2}$, including the edges crossing
the seams. The proof applies to odd and even $d$ alike.

Define the covariant edge angles
\begin{equation}\label{eq:edge-angles}
 a^{q}_{q,r}=\Arg\bigl(e^{2\pi ir/d^{2}}\zeta(q+1,r)\overline{\zeta(q,r)}\bigr),
 \qquad
 a^{r}_{q,r}=\Arg\bigl(\zeta(q,r+1)\overline{\zeta(q,r)}\bigr),
\end{equation}
with principal values in $(-\pi,\pi]$ on positively oriented edges.
On a reversed edge use the negative of the assigned angle, rather than
reapplying the principal-argument convention. A direct check from
\eqref{eq:gluing} shows that both are periodic modulo $d$ in each index,
despite the twist in $\zeta$. The Zak energy \eqref{eq:zak-energy},
counting every positively oriented edge once and without a factor
$1/2$, is
\begin{equation}\tag{L1}\label{L1}
 A_d(\zeta)=\sum_{q,r\ (\mathrm{mod}\ d)}
 \bigl(4\sin^{2}(a^{q}_{q,r}/2)+4\sin^{2}(a^{r}_{q,r}/2)\bigr).
\end{equation}

\begin{theorem}[Universal lower bound]\label{thm:lower}
Let $C_0>0$. For every $d\ge3$ and every admissible $f$ with
$A_d(f)\le C_0\log d$,
\begin{equation}\label{eq:universal}
 A_d(f)\ge2\pi\log d-7\pi\log\log d-O_{C_0}(1).
\end{equation}
In particular
\begin{equation}\tag{L2}\label{L2}
 \liminf_{d\to\infty}\frac{a_d}{\log d}\ge2\pi .
\end{equation}
No assumption is made on the number, locations, or signs of the phase
defects of $f$.
\end{theorem}

\subsection{Exact discrete topological identity}
\label{sec:topology}

\begin{lemma*}[Discrete topological identity]\namedlabel{lem:defects}{Discrete topological identity}
Orient each plaquette in the order $+q,+r,-q,-r$. Its oriented sum of
principal covariant differences has the form
\begin{equation}\tag{L3}\label{L3}
 a^{q}_{q,r}+a^{r}_{q+1,r}-a^{q}_{q,r+1}-a^{r}_{q,r}
 =-\frac{2\pi}{d^{2}}+2\pi n_{q,r},\qquad n_{q,r}\in\Z,
\end{equation}
and the integer defects satisfy
\begin{equation}\tag{L4}\label{L4}
 \sum_{q,r}n_{q,r}=1 .
\end{equation}
\end{lemma*}

\begin{proof}
The product of the four unit complex numbers underlying
\eqref{L3} is $e^{-2\pi i/d^{2}}$, which gives
\eqref{L3}; the seam plaquettes obey the same identity when
the lifts prescribed by \eqref{eq:gluing} are used. Summing
\eqref{L3} over all $d^{2}$ plaquettes cancels every oriented
edge, because the covariant edge angles are periodic, and gives
$-2\pi+2\pi\sum n_{q,r}=0$.
\end{proof}

In particular there is always a nonzero integer defect somewhere. The
formulation already handles the nontrivial torus bundle: no globally
periodic scalar phase has been assumed.

\subsubsection*{Large edges and bad plaquettes}
\label{sec:bad}

Assume $A_d(\zeta)\le C_0\log d$ and put $\eta_d=(\log d)^{-1}$,
taking $d$ large enough that $\eta_d<\pi/4$. Call an edge \emph{large}
if $\abs{a_e}\ge\eta_d$, and a plaquette \emph{bad} if it is incident to
a large edge. From \eqref{L1},
\begin{equation}\tag{L5}\label{L5}
 \#\{\text{large edges}\}\le\frac{A_d(\zeta)}{4\sin^{2}(\eta_d/2)}
 \le C_1\frac{\log d}{\eta_d^{2}},\qquad
 \#\{\text{bad plaquettes}\}\le2\,\#\{\text{large edges}\}.
\end{equation}
For every plaquette that is not bad, all four differences have magnitude
less than $\eta_d$, and \eqref{L3} forces $n_{q,r}=0$ because
$4\eta_d+2\pi/d^{2}<2\pi$. Thus all nonzero defects lie among the
$O((\log d)^{3})$ bad plaquettes. The argument below covers all bad
plaquettes, including those with $n_{q,r}=0$; it does not assume a single
defect and does not attempt to discard expensive neutral cores.

\subsection{Local interpolation and the degree lemma}
\label{sec:interpolation}

Identify the discrete torus with the unit squares of the flat torus
$\R^{2}/d\Z^{2}$, plaquette $(q,r)$ being $[q,q+1]\times[r,r+1]$. Put
\begin{equation}\tag{L6}\label{L6}
 R_d=\frac d{\sqrt{\log d}}=o(d).
\end{equation}
Let $B$ be a Euclidean disk of radius at most $R_d+O(1)$. For large $d$
this disk, with a two-unit collar, has a unique embedded lift to the
plane once a lift of its center $(q_0,r_0)$ is chosen. On the lift use
the gauge
\begin{equation}\label{eq:gauge}
 \zeta'(q,r)=e^{2\pi iqr_0/d^{2}}\zeta(q,r).
\end{equation}
In this gauge the covariant link angles are represented by
$\mathsf A'_q(q,r)=2\pi(r-r_0)/d^{2}$ and $\mathsf A'_r(q,r)=0$: the
covariant $q$-edge phase ratio equals $e^{i\mathsf A'_q}$ times the ordinary
$\zeta'$-phase ratio. For every edge touching the lifted disk,
\begin{equation}\tag{L7}\label{L7}
 \abs{\mathsf A'_e}\le C\frac{R_d+O(1)}{d^{2}}=:\delta_d .
\end{equation}
The gauge is asserted only on this local lift, not globally on the
torus.

\begin{lemma*}[Interpolation on good squares]\namedlabel{lem:interp-good}{Interpolation on good squares}
For an edge $e$ of a good square inside the lifted disk, let
$b_e=\Arg(\zeta'_{\mathrm{head}}\overline{\zeta'_{\mathrm{tail}}})$.
Then $b_e=a_e-\mathsf A'_e$ exactly, and
$\sum_{\partial p}b_e=2\pi n_p=0$ around every good square $p$.
Consequently the four vertex phases of $p$ admit a consistent real lift
$\theta$; bilinearly interpolating that lift across $p$ and
exponentiating gives an $H^{1}$, $S^{1}$-valued map $u=e^{i\theta}$ on
any union of good squares in the disk, with no lift required across a
bad square.
\end{lemma*}

\begin{proof}
Since $\abs{a_e}<\eta_d$ and $\delta_d\to0$, the principal-branch
identity $b_e=a_e-\mathsf A'_e$ holds. Summing around a good square and
using \eqref{L3} together with the circulation $-2\pi/d^{2}$
of $\mathsf A'$ gives $\sum_{\partial p}b_e=2\pi n_p=0$. Interpolants on
adjacent good squares agree on their common edge, since there they
interpolate the same principal phase difference $b_e$.
\end{proof}

The following pointwise estimate avoids paying for a square more than
once when disks or gauges change during the ball growth below. For a
good unit square, write $a_{\mathrm{bottom}}$, $a_{\mathrm{top}}$,
$a_{\mathrm{left}}$, $a_{\mathrm{right}}$ for its four covariant edge
angles, and in local coordinates $(x,y)\in[0,1]^{2}$ define
\begin{equation}\tag{L8}\label{L8}
 \omega(x,y)=(1-y)a_{\mathrm{bottom}}^{2}+ya_{\mathrm{top}}^{2}
 +(1-x)a_{\mathrm{left}}^{2}+xa_{\mathrm{right}}^{2}.
\end{equation}

\begin{lemma*}[Common weight]\namedlabel{lem:weight}{Common weight}
In any of the local gauges \eqref{eq:gauge}, the bilinear phase $\theta$
of Lemma~\ref{lem:interp-good} satisfies, on every good square,
\begin{equation}\tag{L9}\label{L9}
 \abs{\nabla\theta(x,y)}^{2}\le(1+\eta_d)\,\omega(x,y)+C\eta_d^{-1}\delta_d^{2}.
\end{equation}
Moreover
\begin{equation}\tag{L10}\label{L10}
 \sum_{p\ \mathrm{good}}\int_p\omega\le(1+C\eta_d^{2})A_d(\zeta).
\end{equation}
\begin{equation}\tag{L11}\label{L11}
 C\eta_d^{-1}d^{2}\delta_d^{2}\le C'\eta_d^{-1}\Bigl(\frac{R_d+O(1)}d\Bigr)^{2}=O(1).
\end{equation}
\end{lemma*}

\begin{proof}
The derivatives of the bilinear phase are convex combinations of the
corresponding $b_e$; Jensen's inequality and
$(s-t)^{2}\le(1+\eta_d)s^{2}+(1+\eta_d^{-1})t^{2}$ with $s=a_e$,
$t=\mathsf A'_e$ give \eqref{L9}. The weight $\omega$ uses the
periodic, gauge-invariantly defined covariant angles $a_e$, so it is a
single weight independent of the ball or the gauge. Integrating
\eqref{L8} over all good squares counts each edge at most twice
with coefficient $1/2$, and for a good edge
$a_e^{2}\le(1+C\eta_d^{2})\,4\sin^{2}(a_e/2)$; this gives the bound
in \eqref{L10}. The bound \eqref{L11} is the integrated last term of
\eqref{L9} over all $d^{2}$ squares, using \eqref{L6} and
\eqref{L7}.
\end{proof}

\subsubsection*{The cellular degree lemma}
\label{sec:degree}

\begin{lemma}[Cellular degree lemma]\label{lem:degree}
Let $\Gamma=\partial B(c,\rho)$ be the boundary circle of one ball during
a collision-free growth interval of the process in
Section~\ref{sec:growth}, and suppose that a collar of width greater
than two around $\Gamma$ contains no bad plaquette. Let $Q(\Gamma)$ be
the sum of $n_p$ over the bad plaquettes inside $\Gamma$. Then the
interpolated map $u$ of Lemma~\ref{lem:interp-good}, in the local gauge
of the ball enlarged by two units, is defined on a neighborhood of
$\Gamma$, and
\begin{equation}\tag{L12}\label{L12}
 \deg(u|_\Gamma)=Q(\Gamma).
\end{equation}
\end{lemma}

\begin{proof}
Form a cellular two-chain $\Sigma_\Gamma$ from all unit plaquettes whose
centers lie in $B(c,\rho)$, with a harmless consistent tie convention if
a center lies on the circle. If an edge belongs to the cellular boundary
$\partial\Sigma_\Gamma$, the centers of its two incident plaquettes lie on
opposite sides of the circle; hence that edge and both incident
plaquettes lie within a fixed distance less than two of $\Gamma$, and
they are good by the collar hypothesis. The symmetric difference between
the geometric disk and $\Sigma_\Gamma$ is contained in the same good
collar. Therefore the oriented one-cycle $\partial\Sigma_\Gamma$, possibly
with several components, is homologous to $\Gamma$ within a region on
which $u$ is defined. Degree is additive over the components of an
oriented cycle, so
\[
 2\pi\deg(u|_\Gamma)=\sum_{e\subset\partial\Sigma_\Gamma}b_e .
\]
Discrete Stokes, including all interior bad edges, gives
\[
 \sum_{e\subset\partial\Sigma_\Gamma}b_e
 =\sum_{e\subset\partial\Sigma_\Gamma}(a_e-\mathsf A'_e)
 =\Bigl(-\frac{2\pi\#\Sigma_\Gamma}{d^{2}}
 +2\pi\sum_{p\in\Sigma_\Gamma}n_p\Bigr)
 -\Bigl(-\frac{2\pi\#\Sigma_\Gamma}{d^{2}}\Bigr)
 =2\pi\sum_{p\in\Sigma_\Gamma}n_p .
\]
All nonzero $n_p$ occur on bad plaquettes, and the collar ensures that
$\Sigma_\Gamma$ and the geometric disk contain the same bad plaquettes, so
the last sum is $2\pi Q(\Gamma)$. If a circle meets a grid vertex or a
tie occurs, perturb $\rho$ slightly inside the defect-free collar and
pass back by homotopy; alternatively the argument is needed only for
almost every $\rho$, which already suffices for the polar integral below.
\end{proof}

\begin{corollary*}[Annulus bound]\namedlabel{cor:annulus}{Annulus bound}
For a complete Euclidean annulus $r<\abs{x-c}<s$ swept by a ball of
integer charge $Q$ under the collar hypothesis,
\begin{equation}\tag{L13}\label{L13}
 \int_{r<\abs{x-c}<s}\abs{\nabla\theta}^{2}\,dx
 \ge\int_r^s\frac1\rho\,\frac{(2\pi Q)^{2}}{2\pi}\,d\rho
 =2\pi Q^{2}\log\frac sr .
\end{equation}
\end{corollary*}

\begin{proof}
On each circle of radius $\rho$, the polar derivative is the derivative
of a local real lift of $u$ along the circle, whose total increment is
$2\pi Q$ by \eqref{L12}; Cauchy--Schwarz on the circle gives the
integrand.
\end{proof}

The coefficient in \eqref{L13} is $2\pi$, not $\pi$, because
\eqref{L1} contains the full squared-edge energy rather
than half of it. Square lattice contours would lose sharpness through
their anisotropic perimeter; bilinear interpolation is what recovers
circular contours without an energy penalty.

\subsection{Ball growth with arbitrary defects and merges}
\label{sec:growth}

Place an initial Euclidean ball of radius $10$ around the center of each
bad unit square, on the flat torus; each bad square lies strictly inside
its own ball. Merge intersecting balls until the family is disjoint,
replacing two balls of radii $r_1,r_2$ by a containing ball of radius
exactly $r_1+r_2$. Such a ball exists: when the center distance is at
most $r_1+r_2$, choose its center along a shortest segment so that its
distances from the two old centers are at most $r_2$ and $r_1$,
respectively. At all stages the radii and their sum are $o(d)$, so the
lifted Euclidean construction gives embedded torus disks. A replacement
can intersect a third ball; merge again. There are finitely many
replacements, and by \eqref{L5} the sum of radii remains
\begin{equation}\tag{L14}\label{L14}
 S_0=10\,\#\{\text{bad plaquettes}\}\le C_2(\log d)^{3}.
\end{equation}
Now grow every ball homothetically at the same rate: in a time interval
with no collision, its radius is $r_i(t)=t\,r_i(t_0)/t_0$. At a contact,
merge the touching balls in the same way, iterating any resulting
overlaps, and label the new ball by the sum of the old integer charges.
A ball's charge is the sum of $n_p$ over the bad plaquettes assigned to
it; initially every bad plaquette is assigned to its own radius-ten
ball.

\begin{lemma*}[Margin invariant]\namedlabel{lem:margin}{Margin invariant}
For every bad-square center $x$ assigned to a current ball $B(c,r)$,
\begin{equation}\label{eq:margin}
 r-\abs{x-c}\ge10 .
\end{equation}
Consequently every bad square lies more than nine units inside its
assigned ball and, while the balls are disjoint, the boundary circle of
any ball is more than nine units from every bad square assigned to a
different ball. In particular the two-unit good collar required in
Lemma~\ref{lem:degree} is available uniformly, including just before a
collision.
\end{lemma*}

\begin{proof}
The invariant holds initially. During homothetic growth the left side of
\eqref{eq:margin} can only increase. If balls $B(c_1,r_1)$ and
$B(c_2,r_2)$ meet, choose a center $c$ on a shortest lifted segment so
that $\abs{c-c_1}\le r_2$ and $\abs{c-c_2}\le r_1$, and give the
replacement radius $r_1+r_2$. For a center $x$ assigned to the first
ball,
\[
 (r_1+r_2)-\abs{x-c}\ge r_1-\abs{x-c_1}\ge10,
\]
and similarly for the second; recursive merging preserves the invariant.
A point of a unit square is at distance at most $\sqrt2/2$ from its
center, which gives the nine-unit statements.
\end{proof}

If a newly created ball contains, or comes within two units of, a bad
square assigned to a third ball, it intersects that third ball, because
the third center has ten units of inward margin; the prescribed
recursive merger therefore absorbs that ball too. After all overlaps are
resolved, the balls partition the bad plaquettes, so their integer
labels $Q_i$ satisfy $\sum_iQ_i=\sum_pn_p=1$ by
\eqref{L4}. Because the $Q_i$ are integers,
\begin{equation}\tag{L15}\label{L15}
 \sum_iQ_i^{2}\ge1
\end{equation}
at every time. This remains true despite cancellation of positive and
negative defects at mergers: a neutral merged ball may contribute zero,
but the total charge one cannot disappear. No stronger assertion, such
as conservation of $\sum\abs{Q_i}$, is needed.

The radius sum stays exactly $tS_0$, including through mergers, because
a merged radius equals the sum and is not merely bounded by it. Stop at
$T_d=R_d/S_0$; for large $d$, $T_d>1$, and every radius at every time is
at most $R_d=o(d)$, so the lifts of Section~\ref{sec:interpolation} are
available.

Within any collision-free time interval $(t_0,t_1)$, each ball sweeps
its full concentric annulus from radius $r_i(t_0)$ to $r_i(t_1)$. Let
$\mathcal U(t)$ be the union of the current balls. Between collisions
the swept annuli are disjoint because the balls are disjoint. At a
collision the replacement ball contains the old balls, so $\mathcal U(t)$
only jumps outward; the jump region is deliberately not counted. Every
later swept annulus lies outside the post-collision union, while every
earlier swept annulus lies inside it. Hence annuli from different
collision-free intervals are disjoint up to boundaries of measure zero.
This monotonicity is what permits the use of the common weight
\eqref{L8}.

\subsubsection*{Completion of the lower-bound proof}
\label{sec:lower-proof}

No swept annulus meets a bad square, since all bad squares lie inside
the initial union. Each annulus therefore lies in good squares and
admits the local interpolation of Lemma~\ref{lem:interp-good} and the
degree lemma, applied with the gauge of its ball enlarged by two units
and with all good squares meeting the annulus. Squares may meet several
annuli, but the annular subsets themselves are disjoint: integrate the
common pointwise weight $\omega$ over those subsets first, and only then
enlarge to the union of all good squares. At collision instants the
replacement ball may engulf extra territory, which is not charged to any
annulus; this only weakens the estimate. The finite set of collision
times has no effect on the integrals. Combining \eqref{L13} over
all disjoint swept annuli and using \eqref{L15},
\begin{equation}\tag{L16}\label{L16}
 \sum_{\text{annuli}}\int\abs{\nabla\theta}^{2}
 \ge2\pi\int_1^{T_d}\sum_iQ_i^{2}\,\frac{dt}t\ge2\pi\log T_d .
\end{equation}
Although separate annuli may use different gauges,
\eqref{L9} bounds each of their densities by the same lattice
weight $\omega$; disjointness, \eqref{L10}, and \eqref{L11} then give
\begin{equation}\tag{L17}\label{L17}
 2\pi\log T_d\le(1+C\eta_d)A_d(\zeta)+O(1).
\end{equation}
Finally, \eqref{L6} and \eqref{L14} imply
\begin{equation}\tag{L18}\label{L18}
 \log T_d=\log d-\frac12\log\log d-\log S_0
 \ge\log d-\frac72\log\log d-O(1).
\end{equation}
Since $A_d(\zeta)\le C_0\log d$ and $\eta_d=(\log d)^{-1}$, the
multiplicative loss $C\eta_dA_d(\zeta)$ is bounded. Consequently
\eqref{L17} and \eqref{L18} give
\begin{equation}\tag{L19}\label{L19}
 A_d(\zeta)\ge2\pi\log d-7\pi\log\log d-C_{C_0},
\end{equation}
which is \eqref{eq:universal} for sufficiently large $d$. Increasing
$C_{C_0}$ covers the finitely many remaining $d\ge3$, since
$A_d\ge0$. Applying it to a minimizing array for
each $d$, which has $A_d\le C_0\log d$ by the finite Balian--Low upper
bound (or, for odd $d$, by Corollary~\ref{cor:candidate}), gives
\eqref{L2}. \qed

The proof uses only the self-contained interpolation and ball-growth
argument, not an external vortex theorem. The cutoff choice makes the
total gauge error in \eqref{L11} bounded; it need not tend
to zero.

\begin{remark*}[Refinement of the cutoff choice]
The same estimates yield a stronger lower-order bound if the large-edge
threshold and the parameter in Young's inequality are chosen separately.
Write $\ell=\log d$, take the threshold $\tau=\ell^{-1/2}$, and use
$\varepsilon=\ell^{-1}$ in Young's inequality. Keep
$R_d=d/\sqrt\ell$. For $A_d\le C_0\ell$, the analogue of (L5) gives
$O_{C_0}(\ell^2)$ bad plaquettes, hence $S_0=O_{C_0}(\ell^2)$.
On good edges the chord comparison loses a factor $1+O(\tau^2)$,
while the analogue of (L9) is
\[
 |\nabla\theta|^2\le(1+\varepsilon)\omega
       +C\varepsilon^{-1}\delta_d^2.
\]
The integrated gauge error is
$O(\varepsilon^{-1}(R_d/d)^2)=O(1)$, and the multiplicative energy loss
is $O((\varepsilon+\tau^2)A_d)=O_{C_0}(1)$. All good-square and collar
arguments are unchanged for sufficiently large $d$. Consequently
\[
 A_d\ge 2\pi\log(R_d/S_0)-O_{C_0}(1)
     \ge 2\pi\log d-5\pi\log\log d-O_{C_0}(1).
\]
For minimizers along odd $d$ this also improves the additive-gap upper
bound to $5\pi\log\log d+O(1)$. The original, weaker statements of
Theorems~\ref{thm:main} and \ref{thm:lower} and equations (L1)--(L19)
are retained to keep their exact correspondence with the repository.
This two-parameter refinement is not part of the cited Lean formalization.
\end{remark*}

\section{Completion of the proof and interpretation}
\label{sec:completion}

\begin{proof}[Proof of Theorem~\ref{thm:main}]
Corollary~\ref{cor:nonvanishing} gives that $f_d$ is well defined and
admissible for all sufficiently large odd $d$, and
Corollary~\ref{cor:candidate} gives \eqref{eq:candidate-energy}; in
particular $a_d\le A_d(f_d)\le2\pi\log d+C_1$. Choose a minimizing array
for each such $d$. These arrays have a common logarithmic energy bound,
so Theorem~\ref{thm:lower} applies and yields
\[
 a_d\ge2\pi\log d-7\pi\log\log d-C_2 .
\]
Together with the candidate upper estimate this proves
\eqref{eq:two-sided}. In particular $a_d\sim2\pi\log d>0$, and
\[
 0\le\frac{A_d(f_d)}{a_d}-1=\frac{A_d(f_d)-a_d}{a_d}
 \le\frac{7\pi\log\log d+C_3}{2\pi\log d-7\pi\log\log d-C_2}
 \longrightarrow0,
\]
which is \eqref{eq:quotient} and the stated error bounds.
\end{proof}

The theorem is a statement about the full orthonormal-generator class,
not a symmetry-restricted problem. In the original unscaled energy, both
the candidate and the minimum are asymptotic to $2\pi\log d/d^{2}$.

Relative asymptotic optimality permits a fixed positive improvement in
$A_d$, because its minimum diverges logarithmically. The present theorem
does not decide exact or local optimality and establishes only the stated
$O(\log\log d)$ upper bound on the additive gap.

The finite Balian--Low theorem of \cite{NitzanOlsen} gives
logarithmic growth with unspecified comparison constants in this
normalization; the argument here identifies the leading coefficient and
compares the finite-Hermite candidate with the unrestricted minimum.
Related planar XY and continuum vortex results
\cite{AlicandroDeLucaGarroniPonsiglione,CicaleseOrlandoRuf} support the
interpretation, but they are not used as theorems about the twisted
discrete torus.

\appendix
\section{Oscillator approximation and the Gaussian Zak zero}
\label{sec:analytic}

This section proves the estimates on $g_{0,d}$ that the candidate
energy requires. Throughout, $d$ is odd, $h=d^{-1}$, and
$g_0=g_{0,d}$.

\subsection{Spectral convergence of the finite oscillator}
\label{sec:spectral}

Choose the $d^{2}$ nodes $x_j=jh$, $-(d^{2}-1)/2\le j\le(d^{2}-1)/2$,
on the circle $[-d/2,d/2]$ with identified endpoints, and let
$\norm{b}_d^{2}=h\sum_j\abs{b_j}^{2}$. The operator
$\mathsf H_d=d^{2}G_{d^{2}}$ has the quadratic form
\begin{equation}\label{eq:form}
 \mathsf q_d(b)=\langle b,\mathsf H_db\rangle_d
 =h\sum_j\Bigl(h^{-2}\abs{b_{j+1}-b_j}^{2}+V_d(x_j)\abs{b_j}^{2}\Bigr),
 \qquad V_d(x)=4h^{-2}\sin^{2}(\pi hx),
\end{equation}
with cyclic differences; this is \eqref{eq:oscillator} rescaled. In the
centered interval, $\sin(\pi\abs{x}/d)\ge2\abs{x}/d$, hence
$V_d(x_j)\ge16x_j^{2}$; on bounded sets $V_d(x_j)\to4\pi^{2}x_j^{2}$
uniformly. Denote the two lowest eigenvalues of $\mathsf H_d$ by
$\lambda_{0,d}<\lambda_{1,d}$. Its positive $\norm{\cdot}_d$-unit ground
vector is $h_d=\sqrt d\,g_0$, and $\lambda_{0,d}=d^{2}\lambda_{\min}(G_{d^{2}})$.
Let
\[
 H_0=-\partial_x^{2}+4\pi^{2}x^{2},\qquad
 \mathsf q_0(u)=\int_\R\bigl(\abs{u'}^{2}+4\pi^{2}x^{2}\abs{u}^{2}\bigr)\,dx,
\]
and let $\phi(x)=2^{1/4}e^{-\pi x^{2}}$, which has $L^{2}$ norm one.

\begin{proposition*}[Spectral convergence]\namedlabel{prop:spectral}{Spectral convergence}
As $d\to\infty$ through odd integers,
\[
\lambda_{0,d}\to2\pi,\qquad\lambda_{1,d}\to6\pi .
\]
In particular the gap above the ground state is uniformly positive for
all sufficiently large odd $d$.
\end{proposition*}

The proof is a compactness argument that keeps track of the growing
seam.

\begin{lemma*}[Interpolation identities]\namedlabel{lem:interpolation}{Interpolation identities}
Let $I_db$ be the periodic linear interpolant of $b$ between consecutive
nodes and $J_db$ the step function equal to $b_j$ on the centered Voronoi
cell $[x_j-h/2,x_j+h/2)$, the last and first nodes being joined across
the identified endpoints. With $K_d=h\sum_jh^{-2}\abs{b_{j+1}-b_j}^{2}$,
\begin{equation}\tag{A1}\label{A1}
 \norm{J_db}_{L^{2}(-d/2,d/2)}^{2}=\norm{b}_d^{2},\quad
 \int_{-d/2}^{d/2}\abs{(I_db)'}^{2}=K_d,\quad
 \norm{I_db}_{2}^{2}=\norm{b}_d^{2}-\frac{h^{2}}6K_d,\quad
 \norm{I_db-J_db}_{2}^{2}=\frac{h^{2}}{12}K_d .
\end{equation}
These identities hold for complex samples. If $\mathsf q_d(b)\le C$ and
$\norm{b}_d=1$, then $K_d\le C$, $h\sum_jx_j^{2}\abs{b_j}^{2}\le C/16$,
and
\begin{equation}\tag{A2}\label{A2}
 \int x^{2}\abs{J_db(x)}^{2}\,dx
 \le2h\sum_jx_j^{2}\abs{b_j}^{2}+\frac{h^{2}}2\norm{b}_d^{2}
 \le\frac C8+\frac12 .
\end{equation}
\end{lemma*}

\begin{proof}
Direct integration on each edge gives \eqref{A1}; both endpoints
of the seam edge are at distance $h/2$ from an endpoint of the circle,
so the seam is an ordinary edge. The bound $V_d(x_j)\ge16x_j^{2}$ gives
the two consequences of $\mathsf q_d(b)\le C$, and on each cell
$\abs{x-x_j}\le h/2$ gives $x^{2}\le2x_j^{2}+h^{2}/2$, whence
\eqref{A2}.
\end{proof}

\begin{proof}[Proof of Proposition~\ref{prop:spectral}]
\emph{Lower semicontinuity.} Let $b_d$ be $\norm{\cdot}_d$-unit vectors
with $\mathsf q_d(b_d)\le C$, and extend $J_db_d$ by zero outside the
circle. By \eqref{A2}, the mass of $J_db_d$ outside $[-R,R]$ is
$O_C(R^{-2})$ uniformly in $d$. Locally, $I_db_d$ is uniformly bounded
in $H^{1}$, hence precompact in $L^{2}$ on every fixed interval, and
\eqref{A1} transfers this compactness to $J_db_d$. Diagonal
extraction and the tail bound give strong convergence in $L^{2}(\R)$ of
a subsequence of the step functions; in particular, norms and mutual
inner products of any fixed finite family of bounded-energy vectors
survive in the limit. On each bounded interval the interpolants converge
weakly in $H^{1}$, and the step potentials $V_d(x_j)$ on the cells
converge locally uniformly to $4\pi^{2}x^{2}$. Lower semicontinuity and
local strong $L^{2}$ convergence give, for the limit $u$,
\begin{equation}\tag{A3}\label{A3}
 \mathsf q_0(u)\le\liminf_{d\to\infty}\mathsf q_d(b_d),
\end{equation}
first on bounded intervals and then letting their radius grow. Thus no
mass escapes through the seam or to infinity.

\emph{Upper bounds.} For a Schwartz function $f$ let
\begin{equation}\label{eq:periodization}
 S_df(j)=\sum_{k\in\Z}f(x_j+kd)
\end{equation}
be its periodized samples. Schwartz decay and Riemann sums give
$\langle S_df,S_dg\rangle_d\to\langle f,g\rangle_{L^{2}}$, and Taylor
expansion (or Proposition~\ref{prop:fourth-order} below) gives
$\langle S_df,\mathsf H_dS_dg\rangle_d\to\langle f,H_0g\rangle$. The
Gaussian $\phi$ is an eigenfunction of $H_0$ with eigenvalue $2\pi$, and
$x\phi$ is an orthogonal eigenfunction with eigenvalue $6\pi$. Their
sampled two-dimensional span and the min--max principle give
$\limsup\lambda_{0,d}\le2\pi$ and $\limsup\lambda_{1,d}\le6\pi$.

\emph{Identification of the continuum eigenvalues.} The form domain of
$H_0$ embeds compactly in $L^{2}$, by local $H^{1}$ compactness and the
$x^{2}$ tail bound, so min--max applies to $H_0$. With
$\mathsf a=\partial_x+2\pi x$ one has $H_0=\mathsf a^{*}\mathsf a+2\pi$,
and the kernel of $\mathsf a$ is precisely $\C\phi$; hence $2\pi$ is the
lowest eigenvalue and it is simple. The identity
$H_0\mathsf a=\mathsf a(H_0-4\pi)$ shows that an eigenfunction with
eigenvalue strictly between $2\pi$ and $6\pi$ would produce a nonzero
$L^{2}$ distributional eigenfunction of eigenvalue less than $2\pi$. To
exclude this without an unmentioned decay hypothesis, let $w\in L^{2}$
solve $(H_0-\nu)w=0$ distributionally; local ODE regularity and a
compactly supported cutoff $\chi_R$ give
\[
 \int\bigl(\abs{(\chi_Rw)'}^{2}+4\pi^{2}x^{2}\abs{\chi_Rw}^{2}\bigr)
 =\nu\norm{\chi_Rw}_{2}^{2}+\int\abs{\chi_R'}^{2}\abs{w}^{2}.
\]
The factorization bound $2\pi\norm{\chi_Rw}_{2}^{2}$ on the left and
$\norm{\chi_R'}_\infty=O(R^{-1})$ force $w=0$ if $\nu<2\pi$. Finally
$\mathsf a^{*}\phi=4\pi x\phi$ has eigenvalue $6\pi$. Thus the first two
eigenvalues of $H_0$ are exactly $2\pi$ and $6\pi$.

\emph{Lower bounds.} Apply \eqref{A3} to normalized first and second
discrete eigenvectors, extracting their two orthogonal limits
simultaneously. This gives $\liminf\lambda_{0,d}\ge2\pi$, and
$\liminf\lambda_{1,d}\ge6\pi$ by continuum min--max, since every unit
combination of the two limits has form at most the limit of
$\lambda_{1,d}$. Together with the upper bounds this proves
\eqref{A4}, namely
\begin{equation}\tag{A4}\label{A4}
 \lambda_{0,d}\to2\pi,\qquad\lambda_{1,d}\to6\pi .
\end{equation}
\end{proof}

\subsection{A fourth-order approximate ground vector}
\label{sec:fourth-order}

Spectral convergence alone gives $h_d$ only up to $o(1)$, which is not
enough at a moving Zak zero. The following correction is what the
candidate estimate uses.

\begin{proposition*}[Consistency with a fourth-order correction]\namedlabel{prop:fourth-order}{Consistency with a fourth-order correction}
For every fixed Schwartz function $f$,
\begin{equation}\tag{A5}\label{A5}
 \mathsf H_dS_df=S_d\bigl(H_0f+h^{2}\mathsf Af\bigr)+O_{\ell^{2}_d}(h^{4}),
 \qquad
 \mathsf Af=-\frac1{12}f^{(4)}-\frac43\pi^{4}x^{4}f,
\end{equation}
where the implied constant depends on $f$ but not on $d$.
\end{proposition*}

\begin{proof}
Periodization commutes exactly with the centered second difference and
with multiplication by $V_d$, whose period is $d$. Taylor's integral
remainder for the centered second difference is bounded pointwise by
$Ch^{4}\sup_{\abs{z-x}\le h}\abs{f^{(6)}(z)}$, and the global bound
\[
 \Bigl|4h^{-2}\sin^{2}(\pi hx)-4\pi^{2}x^{2}+\frac43\pi^{4}h^{2}x^{4}\Bigr|
 \le Ch^{4}\abs{x}^{6}
\]
follows from the order-six remainder of
$\sin^{2}z=z^{2}-z^{4}/3+O(z^{6})$, valid globally after enlarging $C$
for $\abs{z}\ge1$. Both remainders are $h^{4}$ times functions with a
uniform integrable Schwartz envelope. If
$\abs{F_h(x)}\le C(1+\abs{x})^{-p}$ with $p>2$, then
$\norm{S_dF_h}_d\le C_p$ uniformly: on $\abs{x_j}\le d/2$ separate the
central translate from the sum of the other translates, which is
$O(d^{-p})$, and sum the squares with weight $h$. This establishes
\eqref{A5}, including the seam and all periodized-tail
errors.
\end{proof}

Put
\begin{equation}\label{eq:correction}
 q(x)=\frac{\pi^{3}x^{4}}6-\frac{\pi^{2}x^{2}}4+\frac\pi{32},\qquad
 \psi=q\phi,\qquad
 v_d=S_d(\phi+h^{2}\psi),\qquad
 \Lambda_d=2\pi-\frac{\pi^{2}h^{2}}2 .
\end{equation}

\begin{proposition*}[Fourth-order approximation of the ground vector]\namedlabel{prop:ground}{Fourth-order approximation of the ground vector}
For all sufficiently large odd $d$, $v_d$ is strictly positive,
$\norm{v_d}_d=1+O(h^{4})$, and $w_d=v_d/\norm{v_d}_d$ satisfies
\[
\norm{h_d-w_d}_d\le Ch^{4}.
\]
\end{proposition*}

\begin{proof}
Direct differentiation gives
\[
 \mathsf A\phi=\Bigl(-\frac83\pi^{4}x^{4}+4\pi^{3}x^{2}-\pi^{2}\Bigr)\phi,
 \qquad
 (H_0-2\pi)\psi=\Bigl(\frac83\pi^{4}x^{4}-4\pi^{3}x^{2}+\frac{\pi^{2}}2\Bigr)\phi,
\]
so that $(H_0-2\pi)\psi=-(\mathsf A+\pi^{2}/2)\phi$. Applying
\eqref{A5} separately to $\phi$ and $\psi$, and noting that
$S_d(\mathsf A\psi)$ is uniformly bounded in $\norm{\cdot}_d$, gives
\begin{equation}\tag{A6}\label{A6}
 \norm{(\mathsf H_d-\Lambda_d)v_d}_d\le Ch^{4}.
\end{equation}
The Gaussian moments $\int x^{2}\phi^{2}=1/(4\pi)$ and
$\int x^{4}\phi^{2}=3/(16\pi^{2})$ give $\langle\phi,\psi\rangle=0$, so
$\norm{v_d}_d\to1$; indeed $\norm{v_d}_d=1+O(h^{4})$ by the
superalgebraic sampling error for Schwartz functions. With $s=\pi x^{2}$,
$q/\pi=s^{2}/6-s/4+1/32$ has minimum $-1/16$, so $\phi+h^{2}\psi>0$ and
$v_d>0$ for $h\le1$.

By Proposition~\ref{prop:spectral}, all non-ground eigenvalues of
$\mathsf H_d$ stay a fixed positive distance from $\Lambda_d$ for large
$d$. Decompose $w_d=\alpha_dh_d+z_d$ with $z_d\perp h_d$. The two
components of $(\mathsf H_d-\Lambda_d)w_d$ are orthogonal, so
\eqref{A6} and the gap give $\norm{z_d}_d\le C'h^{4}$. Since
$w_d$ and $h_d$ are both strictly positive, $\alpha_d>0$, whence
$1-\alpha_d=1-\sqrt{1-\norm{z_d}_d^{2}}=O(h^{8})$ and
\eqref{A7}, namely
\begin{equation}\tag{A7}\label{A7}
 \norm{h_d-w_d}_d\le Ch^{4}.
\end{equation}
\end{proof}

\subsubsection*{Uniform approximation of the Zak transform}
\label{sec:zak-approx}

For a Schwartz function $f$ let
\begin{equation}\label{eq:continuous-zak}
 Zf(x,y)=\sum_{r\in\Z}f(x-r)e^{2\pi iry}.
\end{equation}
Unfolding the integer translate in \eqref{eq:periodization} gives the
exact identity
\begin{equation}\tag{A8}\label{A8}
 Z_dS_df(m,n)=Zf(m/d,n/d),\qquad0\le m,n<d .
\end{equation}

\begin{proposition*}[Uniform Zak estimate]\namedlabel{prop:zak-uniform}{Uniform Zak estimate}
With $c_d=1/\norm{v_d}_d\to1$,
\begin{equation}\tag{A9}\label{A9}
 Z_dh_d(m,n)=c_d\bigl\{Z\phi(m/d,n/d)+h^{2}Z\psi(m/d,n/d)\bigr\}+O(h^{3}),
\end{equation}
where the $O(h^{3})$ constant is independent of $m,n$. Since the Zak
transform of a fixed Schwartz function is bounded on the unit square,
the discrepancy between $Z_dh_d$ and $c_dZ\phi(\cdot/d,\cdot/d)$ is
$O(h^{2})$ uniformly.
\end{proposition*}

\begin{proof}
By \eqref{A8}, $Z_dw_d=c_dZ_dv_d$ is exactly the bracket in
\eqref{A9} times $c_d$. For any $e\in\C^{d^{2}}$,
Cauchy--Schwarz gives
$\sup_{m,n}\abs{Z_de(m,n)}\le\sqrt d\,\norm{e}_{\ell^{2}}=d\,\norm{e}_d$.
Apply this to $e=h_d-w_d$ and use \eqref{A7}.
\end{proof}

\subsection{The Gaussian Zak zero and its local phase pattern}
\label{sec:zak-zero}

\begin{proposition*}[The Gaussian Zak zero]\namedlabel{prop:zero}{The Gaussian Zak zero}
The only zero of $F$ in $[0,1)^{2}$ is $z_0=(1/2,1/2)$. It is simple
and conformal in the coordinates $(x,y)$: with $A_0=\partial_xF(z_0)$,
\begin{equation}\tag{A10}\label{A10}
 A_0\ne0,\qquad\partial_yF(z_0)=iA_0,\qquad
 F\bigl(z_0+(s,t)\bigr)=A_0(s+it)+O(s^{2}+t^{2}).
\end{equation}
Consequently there is $c>0$ with
$\abs{F(x,y)}\ge c\,\abs{(x,y)-z_0}$ on the closed unit square.
\end{proposition*}

\begin{proof}
Put $\rho=e^{-\pi}$ and $w=e^{2\pi(x+iy)}$. Apart from the nonvanishing
factor $2^{1/4}e^{-\pi x^{2}}$, $F$ equals
$L(w)=\sum_{r\in\Z}\rho^{r^{2}}w^{r}$. Consider the convergent product on
$\C^{*}$
\[
 P(w)=\prod_{k=1}^{\infty}(1+\rho^{2k-1}w)(1+\rho^{2k-1}w^{-1}).
\]
Both $P(\rho^{2}w)$ and $L(\rho^{2}w)$ equal $\rho^{-1}w^{-1}$ times
their unshifted values. Comparing Laurent coefficients, the coefficient
of $w^{r}$ in $P$ is $c_0\rho^{r^{2}}$, where the constant coefficient
$c_0$ is positive because all product coefficients are nonnegative and
the empty selection contributes one. Thus $L=P/c_0$, and $L$ has no zeros
other than the zeros of the factors. For $0\le x,y<1$ one has
$1\le\abs w<\rho^{-2}$, so exactly one factor can vanish, namely at
$w=-\rho^{-1}=-e^{\pi}$, that is, at $(x,y)=(1/2,1/2)$. Only one factor
vanishes there, so the zero is simple as a function of $w$; since
$w=e^{2\pi(x+iy)}$ is a conformal coordinate and the real factor does
not vanish, the first-order term at $z_0$ is $A_0(s+it)$, which is
\eqref{A10}.

Pairing the terms $r$ and $1-r$ in \eqref{eq:continuous-zak} shows
directly that $F(z_0)=0$ and
\[
 A_0=-4\pi\sum_{k\ge0}(-1)^{k}(k+\tfrac12)\phi(k+\tfrac12).
\]
The summand magnitudes strictly decrease (already the first ratio is
$3e^{-2\pi}<1$), so this alternating series is nonzero, which gives an
independent check of $A_0\ne0$. The real Jacobian of $F$ at $z_0$ is
therefore invertible, and compactness of the closed square away from
$z_0$, together with \eqref{U1}, gives the lower bound
$\abs{F(x,y)}\ge c\,\abs{(x,y)-z_0}$ after reducing $c$.
\end{proof}

\begin{corollary*}[Eventual nonvanishing]\namedlabel{cor:nonvanishing}{Eventual nonvanishing}
For all sufficiently large odd $d$, $\min_{m,n}\abs{Z_dh_d(m,n)}\ge c'h$.
In particular $Z_Ng_{0,d}$ has no zero entries, and $f_d$ is well
defined and admissible.
\end{corollary*}

\begin{proof}
For odd $d$, every grid point $(m/d,n/d)$ has distance at least
$h/\sqrt2$ from $z_0$, since $\abs{2m-d}\ge1$ and $\abs{2n-d}\ge1$.
Proposition~\ref{prop:zero} gives $\abs{F(m/d,n/d)}\ge ch/\sqrt2$, and
\eqref{A9} gives
$\abs{Z_dh_d(m,n)}\ge c_dch/\sqrt2-O(h^{2})$, which is positive for
large $d$. By \eqref{eq:zak-identity} the entries of $Z_Ng_{0,d}$ are
nonzero, so $f_d$ is defined, and $\abs{Z_Nf_d}=\abs{\cJ(Z_Ng_{0,d})}=1/d$
makes it admissible.
\end{proof}

This proves eventual nonvanishing without assuming the all-odd-$d$
nonvanishing clause of \cite[Conjecture~V.2]{LammersStampe}.

\clearpage
\section*{Formalization status}
The numbering here agrees with the paper referenced by the companion
Lean repository \cite{Lean}. Its detailed roadmap records the Gaussian
vortex estimate (U4) as \texttt{vortex2\_uncond} (item K4), after the
Gaussian zero hypothesis was discharged. The finite-Hermite approximation
(A9), denoted [HA], and the twisted-array lower bound, denoted
[HL$\zeta$], remain inputs to \nolinkurl{main_odd_of_approx_uncond}.
Thus neither Theorem~\ref{thm:main} nor Theorem~\ref{thm:lower} is claimed
here to have a complete Lean proof. This status is based on the detailed
roadmap as consulted on December 4, 2026.

There is a convention difference in the interpolation helper (item L4b):
The file for item L4b uses a left-endpoint step function,
with squared interpolation error $h^2K_d/3$. Equation~\eqref{A1}
uses centered Voronoi cells, with error $h^2K_d/12$. These are different
step functions, not conflicting values for the same definition. The
centered-cell identity is retained here and is not identified with that
Lean helper verbatim.

\section*{Acknowledgments}
The author acknowledges OpenAI Astra for assistance with the proof
search, verification, and preparation of the research note on which
this manuscript is based. This assistance does not constitute
independent peer review. The argument is written out in full, including
the topological degree lemma and the spectral approximation, so that its
conclusions can be checked independently. Responsibility for the
mathematical claims and bibliographic choices remains with the author.

\providecommand{\bysame}{\leavevmode\hbox to3em{\hrulefill}\thinspace}

\end{document}